\documentclass[11pt]{amsart}
\usepackage[T1]{fontenc}
\usepackage{lmodern}
\usepackage{amssymb,amsmath}
\usepackage{mathtools}
\mathtoolsset{showonlyrefs}

\usepackage[margin=2.4cm]{geometry}
\usepackage[hidelinks]{hyperref}
\usepackage[foot]{amsaddr}
\usepackage[hang,flushmargin]{footmisc}

\newtheorem{theorem}{Theorem}

\newtheorem{lemma}{Lemma}[section]
\newtheorem{proposition}[lemma]{Proposition}
\theoremstyle{remark}
\newtheorem{remark}[lemma]{Remark}
\newtheorem{example}[lemma]{Example}

\newcommand{\R}{\mathbb{R}}
\newcommand{\Z}{\mathbb{Z}}

\newcommand{\C}{\mathbb{C}}
\newcommand{\G}{\mathcal{G}}
\newcommand{\Hp}{\mathbb{H}}

\title[Weaving of Gaussian Gabor frames]{Lattice automorphisms and the weaving of Gaussian Gabor frames: a research announcement}

\author{Markus Faulhuber}
\email{markus.faulhuber@univie.ac.at}

\author{Costanza Lazzeri}
\email{costanza.lazzeri@univie.ac.at}

\address{Faculty of Mathematics, University of Vienna \\ Oskar-Morgenstern-Platz 1, 1090 Vienna, Austria}

\thanks{This work was supported in whole or in part by the Austrian Science Fund (FWF). \href{https://doi.org/10.55776/PAT5102224}{10.55776/PAT5102224}. For open access purposes, the authors have applied a CC BY public copyright license to any author accepted manuscript version arising from this submission.\\
*The authors gratefully acknowledge feedback from Karlheinz Gröchenig.}
\date{\today}

\subjclass[2020]{42C15; 42C40, 30D15}
\keywords{Gabor frame, weaving frames, Gaussian window, metaplectic operator, Zak transform, Jensen's formula}

\begin{document}
\begin{abstract}
    Bemrose, Casazza, Gr\"ochenig, Lammers, and Lynch asked whether Gabor frames over a common lattice generated by rotated dilated Gaussian windows are always woven. We answer this question negatively and show that the automorphisms of the lattice govern the answer. Applying the metaplectic operator of a unipotent lattice automorphism to a window yields a partner window whose Gabor system has identical frame bounds. On a single fiber of the Zak transform, this operator acts like a time-frequency shift that permutes the cosets of a sublattice. Consequently, for every lattice of rational density strictly between one and two and every window in the Feichtinger algebra, the Gabor systems generated by the window and by its partner are not woven. With finitely many windows, this extends to all rational densities strictly between one and the number of windows. Conversely, if the choice of window is constant along the direction fixed by the automorphisms, then weaves of Gaussian Gabor frames are frames with uniform bounds whenever the density exceeds the number of windows, rational or not.
\end{abstract}

\maketitle

\vspace*{-1cm}

\section*{Statement*}
Large language models have changed mathematical research at a pace few anticipated. Within a few weeks in autumn 2026, a single release documented full or partial solutions to more than 370 open problems \cite{OAI26b}. A formally verified proof established finite-time blowup for the forced Navier–Stokes equations \cite{OAI26a}. On November 20, 2026, Alpöge announced an AI-assisted proof of the Riemann hypothesis, including the generalized Riemann hypothesis for Dirichlet $L$-functions~\cite{Alp26}. The next day, the Lean FRO and the Mathlib Initiative certified the Lean statement and proof of the Riemann hypothesis~\cite{LeanRH26}. Results are produced faster than the mathematical community can digest them.

This raises a question that we as mathematicians must address now: how do we train young researchers? Doctoral students do not become mathematicians by obtaining results, but by working through them. They learn the methods, test the ideas, and find out why the arguments work. This takes months of intense study and passion, and not the time spent prompting.

In the present climate, a project kept private for months is likely to be overtaken. An overnight project completed by the advisor leaves the student with nothing to learn. We therefore propose, and try out here, a different practice. This note announces the main results of a project and outlines the key arguments. The full paper, with complete proofs, will be included in the second author's doctoral thesis and will replace this note as its revised version. We have deliberately not used AI tools to complete the paper, although this would be rather easy.

We ask colleagues who use the results presented here to cite this note, and we hope it will serve as an example of how the community might protect the time young researchers need to learn.

\vspace*{1cm}

\section{The question}

Two frames $(\varphi_i)_{i\in I}$, $(\psi_i)_{i\in I}$ in a separable Hilbert space $\mathcal{H}$ are \emph{woven} if there are $0<A\le B$ such that for every $\sigma\subseteq I$ the family $(\varphi_i)_{i\in\sigma}\cup(\psi_i)_{i\in I\setminus\sigma}$ is a frame with bounds $A,B$.

We consider the case $\mathcal{H} = L^2(\R)$ and Gabor systems of the form
\begin{equation}
    \mathcal{G}(g,\Lambda) = \{\pi(\lambda) g : \lambda \in \Lambda \subset \R^2\}.
\end{equation}
By $\pi(z) = \pi(x,\omega)$, we denote the usual time-frequency shift by $z=(x,\omega) \in \R^2$, and the window $g$ will be chosen from the modulation space $M^1(\R)$, also known as Feichtinger's algebra $S_0(\R)$. 
Let $\Lambda \subset \R^2$ be a full-rank lattice and denote its covolume by $\mathrm{vol}(\Lambda)$. The density is given by $D(\Lambda)=1/\mathrm{vol}(\Lambda)$.
For $\Lambda\subset\R^2$, windows $g_0,\dots,g_{M-1}$ and a \emph{selector} $\varepsilon:\Lambda\to\{0,\dots,M-1\}$ we call the system
\begin{equation}
    W_\varepsilon=\{ \pi(\lambda)g_{\varepsilon(\lambda)} : \lambda\in\Lambda \}
\end{equation}
a \emph{weave}. Bemrose, Casazza, Gröchenig, Lammers, and Lynch asked whether Gabor frames over a common lattice generated by rotated Gaussians are always woven, and expected a positive answer~\cite{BCGLL16}. Since their Gaussians carry a dilation parameter and the rotations are unspecified, we interpret the windows as metaplectic rotations of dilated Gaussians. Up to constant factors, this is precisely the class of generalized Gaussians $e^{\pi i\tau t^2}$, $\tau\in\mathbb{H} = \{ z \in \C : \operatorname{Im} z > 0\}$.

For general windows, the answer is trivially negative: if $\lambda \in \Lambda \setminus (2\Lambda)$, then $\G(\pi(\lambda)g,\Lambda)$ is a reindexing of $\G(g,\Lambda)$, and a suitable selector produces every element of $\G(g,\Gamma)$ twice, where $\Gamma \subset \Lambda$ has index two. Thus, for $D(\Lambda)<2$, this is never a frame. Time-frequency shifted Gaussians are not centered rotated Gaussians, so the question asks for \emph{centered} partners.

The natural source of such partners is the set of lattice automorphisms. Let $\Lambda = c\,U\mathbb{Z}^2$ with $U\in SL(2,\R)$ and $c>0$. A matrix $S\in SL(2,\R)$ satisfies $S\Lambda=\Lambda$ if and only if $U^{-1}SU\in SL(2,\mathbb{Z})$. Thus the automorphism group of $\Lambda$ in $SL(2,\R)$ is $U \, SL(2,\mathbb{Z}) \, U^{-1}$, a conjugate of the modular group, which coincides with $SL(2,\mathbb{Z})$ only if $\Lambda$ is a rescaled copy of $\mathbb{Z}^2$. For any such $S$, the covariance
\begin{equation}\label{eq:covariance}
    \mu(S)\pi(\lambda)=\zeta_\lambda\,\pi(S\lambda)\mu(S),
    \quad \zeta_\lambda \in \C, \ |\zeta_\lambda|=1,
\end{equation}
shows that $\G(\mu(S)g,\Lambda)=\G(\mu(S)g,S\Lambda)$ is frame-equivalent to $\mu(S)\G(g,\Lambda)$, where $\mu(S)$ is the metaplectic operator associated with $S$. In particular, both systems have the same optimal frame bounds. Moreover, $\mu(S)$ maps the family of generalized Gaussians $\varphi_\tau(t)=e^{\pi i\tau t^2}$, $\tau\in\Hp$, onto itself: up to a unimodular constant, $\mu(S)\varphi_\tau=\varphi_{S \circ \tau}$, where $S \circ \tau$ is the induced Möbius action on $\Hp$. Since the stabilizer of $\tau=i$ consists only of rotations, every automorphism of $\Lambda$ that is not a rotation maps the standard Gaussian $\varphi_i$ to a genuinely different generalized Gaussian. For instance, a vertical shear
\begin{equation}
    V_q =
    \begin{pmatrix}
        1 & 0\\
        q & 1
    \end{pmatrix},
    \quad q \in \R,
\end{equation}
acts as the chirp multiplication $\mu(V_q)f(t) = e^{\pi i q t^2}f(t)$, which sends $\varphi_\tau$ to $\varphi_{\tau+q}$.


\section{Main results}

A vector $v\in\Lambda$ is primitive if $\Lambda\cap\R v=\Z v$, and $S$ is unipotent if $(S-I)^2=0$. Such an $S \neq I$ fixes exactly one line pointwise. The frames $\G(g_0,\Lambda),\dots,\G(g_{M-1},\Lambda)$ are \emph{woven} if there are $0<A\le B$ such that every weave $W_\varepsilon$ is a frame with bounds $A,B$. To show that frames are not woven, it suffices to exhibit a single weave that is not a frame.

\begin{theorem}[Non-weaving below density two]\label{thm:A}
    Let $D(\Lambda)\in\mathbb{Q}\cap(1,2)$ and let $v\in\Lambda$ be primitive. There are infinitely many unipotent $S$ with $S\Lambda=\Lambda$ and $Sv=v$ such that, for every $g\in S_0(\R)$ for which $\G(g,\Lambda)$ is a frame, $\G(\mu(S)g,\Lambda)$ is a frame with the same optimal bounds and the two frames are not woven. Moreover, $g$ can be chosen as a generalized Gaussian such that $g$ and $\mu(S)g$ are, up to constants, rotations of one dilated Gaussian.
\end{theorem}

\begin{remark}[Endpoints]
    At $D(\Lambda)=1$ Theorem~A is void (Balian--Low). At $D(\Lambda)=2$, the statement is void for odd windows~\cite{LN13,Fau19}. It holds, e.g., for Gaussians at $D(\Lambda) = 2$  (Example~\ref{ex:density2}).
\end{remark}

\begin{theorem}[$M$ windows]\label{thm:B}
    Let $M\ge 2$ and $D(\Lambda)\in\mathbb{Q}\cap(1,M)$. There are unipotent automorphisms $S_1,\dots,S_{M-1}$ of $\Lambda$ with a common fixed vector such that, for every $g\in S_0(\R)$ for which $\G(g,\Lambda)$ is a frame, the $M$ frames $\G(\mu(S_k)g,\Lambda)$, $k=0,\dots,M-1$, where $S_0=I$, have identical optimal bounds and are not woven.
\end{theorem}
For $D(\Lambda)<2$, Theorem~\ref{thm:B} follows from Theorem~\ref{thm:A}, since a weave of two of the frames is a weave of all $M$. Conversely, the case $M = 2$ of Theorem~\ref{thm:B} gives the non-weaving part of Theorem~\ref{thm:A}. Yet, Theorem~\ref{thm:A} adds the prescribed direction, infinitely many automorphisms, and the Gaussian pairs, and answers \cite[Problem 1]{BCGLL16} directly, which is why we state it separately.

\begin{theorem}[Weaving above density $M$ along the fixed direction]\label{thm:C}
    Let $M\ge1$, let $D(\Lambda)>M$, rational or not, let $v\in\Lambda$ be primitive, and let $S_1,\dots,S_{M-1}$ be unipotent automorphisms of $\Lambda$ with $S_iv=v$. Let $g$ be a generalized Gaussian, $g_0=g$ and $g_i=\mu(S_i)g$. Then there are $0<A\le B$ such that every weave whose selector is constant on each coset $\lambda+\mathbb{Z}v$ is a frame with bounds $A, B$.
\end{theorem}

Theorems~\ref{thm:A} and~\ref{thm:C} concern two different ways in which the selector can be aligned with the direction $v$ fixed by the automorphisms. In Theorem~\ref{thm:C}, the selector is constant along every line $\lambda+\mathbb{Z}v$. In the proof of Theorem~\ref{thm:A}, it alternates along these lines: there is $k\in\mathbb{N}$ such that translation by $kv$ exchanges the two windows, i.e., $\varepsilon(\lambda+kv)=1-\varepsilon(\lambda)$ for all $\lambda\in\Lambda$.

\section{The mechanism: chirps on fiber grids}

\emph{Rectification.} Let $D(\Lambda)=q/R$ with $q,R\in\mathbb{N}$, not necessarily coprime, and let $v\in\Lambda$ be primitive. Replacing $(q,R)$ by $(kq,kR)$ does not change the lattice, only its decomposition into cosets of the coarser sublattice $\Gamma_{kR}$. We use this freedom to make $q$ even (Theorem~\ref{thm:A}) or divisible by $M$ (Theorem~\ref{thm:B}). Since $v$ is primitive, there is a matrix in $SL(2,\R)$ that maps $v$ onto $(0,\frac{R}{q})$ and $\Lambda$ onto
\begin{equation}
    \Lambda_{q,R}=\mathbb{Z}\times\tfrac{R}{q}\mathbb{Z}=\bigsqcup_{j=0}^{q-1}\Big(\Gamma_R+\big(0,\tfrac{jR}{q}\big)\Big),\qquad \Gamma_R=\mathbb{Z}\times R\mathbb{Z}.
\end{equation}
Applying the covariance \eqref{eq:covariance} to every element of a weave, we may work in these coordinates. The unipotent automorphisms of $\Lambda_{q,R}$ fixing $(0,\frac{R}{q})$ are the shears $(x,\omega)\mapsto(x,\omega+\delta x)$ with $\delta\in\frac{R}{q}\mathbb{Z}\setminus\{0\}$, and their metaplectic operators are, up to constants, the chirps $\mu(V_\delta) f(t)=e^{\pi i\delta t^2}f(t)$.

\medskip

\emph{Fiberization.} A selector is \emph{frequency-periodic} if $\varepsilon(k,\frac{R}{q}j)=\varepsilon_j$ depends only on $j \bmod q$. Since
\begin{equation}
    \pi\left(k,Rl+\frac{jR}{q}\right)=e^{2\pi i jRk/q} \, \pi(k,Rl) \, \pi\left(0,\frac{jR}{q}\right),
\end{equation}
the weave is then frame-equivalent to $\bigcup_{j}\G(h_j,\Gamma_R)$ with $h_j=\pi(0,\frac{jR}{q})g_{\varepsilon_j}$.

We use the Zak transform
\begin{equation}
    Zf(x,\omega) = \sum_{k\in\mathbb{Z}}f(x-k)e^{2\pi ik\omega}
\end{equation}
and its vector-valued version
\begin{equation}
    \mathcal{Z}_R f(x,\omega) = \left( Zf \left(x+\frac{l}{R},\omega \right) \right)_{l=0}^{R-1}.
\end{equation}
By the Zibulski--Zeevi representation~\cite{ZibZee97}, $\bigcup_j\G(h_j,\Gamma_R)$ is a frame if and only if $\Phi_\varepsilon\Phi_\varepsilon^*$ is uniformly invertible on $[0,\frac1R)\times[0,1)$, where
\begin{equation}
    \Phi_\varepsilon(x,\omega)
    =
    \Big(
    \mathcal{Z}_Rh_0(x,\omega)
    \ \big| \ \cdots \ \big| \
    \mathcal{Z}_Rh_{q-1}(x,\omega)
    \Big)
    \in \mathbb{C}^{R\times q}.
\end{equation}
In other words, the Zak transform decomposes the frame operator of the weave into the $R\times R$ matrices $\Phi_\varepsilon(x,\omega)\Phi_\varepsilon(x,\omega)^*$, one for each point $(x,\omega)$. We call $\Phi_\varepsilon(x,\omega)$ the \emph{fiber} at $(x,\omega)$, and the family $\{\Phi_\varepsilon(x_0,\omega):\omega\in[0,1)\}$ the \emph{fiber over} $x_0$.

For a window $g$ in the Wiener amalgam space $W(C,\ell^1)\supset S_0(\R)$, the matrix $\Phi_\varepsilon$ is continuous, so a rank defect at a single point already rules out the frame property. Note that $\mathcal{Z}_R h(x_0,\omega)$ depends only on the restriction of $h$ to the grid $x_0+R^{-1}\mathbb{Z}$.

\begin{lemma}[Chirps on fiber grids]\label{lem:chirp}
    Let $R\in\mathbb{N}$, $m\in\mathbb{Z}$, $x_0\in\R$. Then there is $\kappa\in\mathbb{C}$, $|\kappa|=1$, with
    \begin{equation}
        e^{\pi iR^2mt^2}=\kappa\,e^{2\pi i (R^2mx_0+\frac{Rm}{2}) t},
        \quad \forall  t \in x_0+R^{-1}\mathbb{Z}.
    \end{equation}
\end{lemma}

\begin{proof}
    For $s \in \Z$, write $t=x_0+\frac{s}{R}$ and use $e^{\pi ims^2}=e^{\pi ims}$, since $s^2\equiv s \pmod 2$.
\end{proof}

\medskip

Conversely, a chirp $\mu(V_\delta)$ restricts to a constant times a character on such a grid only if $\delta\in R^2\mathbb{Z}$. Hence, on the fiber over $x_0$, the chirped window $\mu(V_{R^2m})g$ behaves exactly like the modulated window $\pi(0,\nu)g$, where we set $\nu = R^2mx_0+\frac{Rm}{2}$ and since, for $l \in \mathbb{Z}$,
\begin{equation}
    \mathcal{Z}_R (\pi(0,lR) \, g)(x_0,\omega)=e^{2\pi ilRx_0}\,\mathcal{Z}_R \, g(x_0,\omega)
    \quad \forall \omega \in [0,1],
\end{equation}
a modulation by $\nu\equiv\frac{pR}{q}\pmod R$ moves the column of coset $j$ to that of coset $j+p$.

\begin{proposition}[Fiberwise collapse]\label{prop:collapse}
Let $g\in W(C,\ell^1)$, $m_0,\dots,m_{M-1}\in\mathbb{Z}$, $g_i=\mu(V_{R^2m_i})g$, and let $x_0\in[0,\frac1R)$ be such that $R^2m_ix_0+\frac{Rm_i}{2}\equiv\frac{p_iR}{q}\pmod R$ with $p_i\in\mathbb{Z}$. For every frequency-periodic selector, the $j$-th column of $\Phi_\varepsilon(x_0,\omega)$ is a unimodular multiple of $\mathcal{Z}_R\big(\pi(0,\frac{j'R}{q})g\big)(x_0,\omega)$, where $j'\equiv j+p_{\varepsilon_j}\pmod q$. Consequently,
\begin{equation}
\operatorname{rank}\Phi_\varepsilon(x_0,\omega)\le N_\varepsilon:=\#\{\,j+p_{\varepsilon_j} \bmod q:\ j=0,\dots,q-1\,\},
\end{equation}
and if $N_\varepsilon<R$, the weave $W_\varepsilon$ over $\Lambda_{q,R}$ is not a frame.
\end{proposition}

It remains to choose the fiber.
\newline
(a) For every $m\neq0$ there is $x_0\in[0,\frac1R)$ with $R^2mx_0+\frac{Rm}{2}\equiv\frac R2\pmod R$; if $m$ is odd, $x_0=0$ works. 
\newline
(b) For $M\ge2$, $x_0=(\frac12-\frac1M)/R$ and $m_k=k$ give $R^2kx_0+\frac{Rk}{2}\equiv-\frac{kR}{M}\pmod R$.

\begin{proof}[Proof of Theorem~\ref{thm:A}]
    Write $D(\Lambda)=q/R \in (1,2)$ with $q$ even; then $\frac q2<R$. Take $m_0=0$ and $m_1=m\neq0$. In rectified coordinates, the automorphism in Theorem~A is the shear $V_{R^2m}$, which fixes $(0,\frac Rq)$ and maps $\Lambda_{q,R}$ onto itself. Choose $x_0$ as in (a), so that $p_0=0$ and $p_1=\frac q2$, and a selector that alternates along $v$, i.e., $\varepsilon_{j+q/2}=1-\varepsilon_j$. Then $\{j+p_{\varepsilon_j}\}=\{j:\varepsilon_j=0\}$ has $\frac q2<R$ elements. This means, on the fiber over $x_0$, the chirped window acts like the trivial partner $\pi(0,\frac R2)g$, which swaps the cosets $j$ and $j+\frac q2$, and the weave collapses to a single-window system of density $D/2<1$ with every column doubled.
    
    Globally nothing happens: since $R^2m\in R\mathbb{Z}$, the shear $V_{R^2m}$ maps every coset of $\Gamma_R$ onto itself. Different $m$ give different automorphisms, and the frame bounds agree by Section~1.
    
    For the Gaussian addendum, let $p\in\Hp$ be such that the rectifying metaplectic operator maps $\varphi_i$ to a multiple of $\varphi_p$, and choose $\tau\in\Hp$ with $\operatorname{Re}\tau=\operatorname{Re}p-\frac{R^2m}{2}$. Then $\tau$ and $\tau+R^2m$ have the same distance to $p$ and the same imaginary part. Since metaplectic operators preserve the quantity $|\sigma-\rho|^2/(\operatorname{Im}\sigma\operatorname{Im}\rho)$ for generalized Gaussians $\varphi_\sigma,\varphi_\rho$, the windows corresponding to $\varphi_\tau$ and $\mu(V_{R^2m})\varphi_\tau=\varphi_{\tau+R^2m}$ have ambiguity functions whose level sets are ellipses of the same eccentricity, i.e., they are rotations of one dilated Gaussian, up to constants.
\end{proof}

\begin{proof}[Proof of Theorem~B]
    Write $D(\Lambda)=q/R \in (1,M)$ with $M\mid q$. Then $\frac qM<R$. Take chirp-multiplied windows $g_k=\mu(V_{kR^2})g$, $x_0$ as in (b), and split the cosets into $M$ consecutive groups $B_k=\{\frac{kq}{M},\dots,\frac{(k+1)q}{M}-1\}$, $k=0,\dots,M-1$, using the window $g_k$ on the cosets in $B_k$, i.e., $\varepsilon_j=k$ for $j\in B_k$. Then $p_k=-\frac{kq}{M}$ maps $B_k$ onto $B_0$, so $N_\varepsilon=\frac qM<R$.
\end{proof}

\begin{example}[Density $2$]\label{ex:density2}
    Let $\Lambda_0=2^{-1/2}\mathbb{Z}^2$, so that $q=4$ and $R=2$. For $y>0$ and odd $m$, the windows $g_\pm(t)=e^{-\pi yt^2}e^{\pm4\pi imt^2}$ generate Gaussian Gabor frames over $\Lambda_0$. Their parameters $\tau_\pm=\pm4m+iy$ are mirror images in the imaginary axis, so $g_\pm$ are rotations of one dilated Gaussian. The weave that uses $g_+$ at the points $\big(\tfrac{k}{\sqrt2},\tfrac{n}{\sqrt2}\big) \in 2^{-1/2} \Z^2$ with $n \bmod 4\in\{0,1\}$ and $g_-$ at all other points is not a frame. Here, the collapsed fiber over $x=0$ is a $2\times2$ square matrix. Its two distinct columns, in rectified coordinates, are $\big(\mathcal{Z}g_+(0,\frac14),\mathcal{Z}g_+(\frac12,\frac14)\big)^T$ and $\big(\mathcal{Z}g_+(0,-\frac14),\,i\,\mathcal{Z}g_+(\frac12,-\frac14)\big)^T$, and they coincide because $g_+$ is even and $\mathcal{Z}g(x+1,\omega) = e^{2\pi i\omega} \mathcal{Z}g(x,\omega)$.
\end{example}

\begin{example}[Density $3/2$]\label{ex:density32}
    Let $\Lambda_0=a\mathbb{Z}\times a\mathbb{Z}$ with $a=\sqrt{2/3}$, so that $q=6$ and $R=4$. For $y>0$ and $m\in\mathbb{Z}\setminus\{0\}$, the windows $g_\pm(t)=e^{-\pi yt^2}e^{\pm12\pi imt^2}$ generate Gaussian Gabor frames over $\Lambda_0$, and as in Example~\ref{ex:density2}, $\tau_\pm=\pm12m+iy$ are mirror images in the imaginary axis. The weave that uses $g_+$ at the points $(ak,an)$ with $n \bmod 6\in\{0,1,2\}$ and $g_-$ at all other points is not a frame. Here no extra zero is needed: for odd $m$, the $4\times6$ fiber matrix over $x=0$ has only three distinct columns, up to unimodular factors.
\end{example}

\section{Weaving above density \texorpdfstring{$M$}{M}}
In this section we outline the proof of Theorem~\ref{thm:C}. The argument follows the strategy of Faulhuber and Petersen~\cite{FP26} and Lemvig~\cite{Lem26} (bounded coefficients, quasi-periodic Gaussian series, and a Jensen-type zero count). However, the Wronskian amplification for Gaussian windows is not needed. Instead, a product of $M$ functions suffices.

After rectification as in Section~3, now with $\Lambda=\alpha\mathbb{Z}\times\mathbb{Z}$, $v=(0,1)$ and $\alpha=\operatorname{vol}(\Lambda)<\frac1M$, the selector is constant on the columns $\{x\}\times\mathbb{Z}$, $x\in\alpha\mathbb{Z}$, and we write $\varepsilon(x)$ for its value on the column through $x$. The windows become $g_i=\mu(V_{\delta_i})\varphi_\tau$ with $\delta_0=0$ and $\delta_i\alpha\in\mathbb{Z}$. The upper frame bounds of all such weaves are bounded uniformly by Schur's test. For the lower bounds, we argue by contradiction and assume that they are not bounded away from zero.

\medskip

\emph{Step 1 (Reduction to a uniqueness problem).}
By Parseval's identity in the frequency variable,
\begin{equation}
\sum_{x\in\alpha\mathbb{Z}}\sum_{n\in\mathbb{Z}}|\langle f,\pi(x,n)g_{\varepsilon(x)}\rangle|^2=\int_0^1\|P_\varepsilon(t)a_t\|_{\ell^2}^2\,dt,
\end{equation}
where $a_t=(f(t+k))_{k\in\mathbb{Z}}$ and $P_\varepsilon(t)$ is the matrix with entries $P_\varepsilon(t)_{x,k}=\overline{g_{\varepsilon(x)}(t+k-x)}$, $x\in\alpha\mathbb{Z}$, $k\in\mathbb{Z}$. Since the lower bounds degenerate, there are selectors $\varepsilon^{(n)}$, points $t_n$ and unit vectors $a^{(n)}\in\ell^2(\mathbb{Z})$ with $\|P_{\varepsilon^{(n)}}(t_n)a^{(n)}\|_{\ell^2}\to0$. We cut these vectors into pieces of length $L$ with a smooth partition of unity; the error this causes is small for large $L$ because the windows satisfy
\begin{equation}
    \sum_n(1+|n|)\sup_{[n,n+1]}|g_i|<\infty.
\end{equation}
This yields finitely supported vectors $b^{(n)}$ with $\sup_k|b^{(n)}_k|=1$ and $\sup_x|(P_{\varepsilon^{(n)}}(t_n)b^{(n)})_x|\to0$. We now shift each $b^{(n)}$ so that an entry of modulus one sits at the index $0$, and shift the selector $\varepsilon^{(n)}$ along with it. Since the shifted vectors are bounded and the selectors take only $M$ values, a diagonal argument gives a subsequence along which the shifted vectors converge entrywise to some $c\in\ell^\infty(\mathbb{Z})$ with $|c_0|=1$, the shifted columns converge to a translate $s+\alpha\mathbb{Z}$, $s\in[0,\alpha]$, and the window chosen at each column is eventually constant. Recording these eventual choices defines a selector $\varepsilon_\infty$ on $s+\alpha\mathbb{Z}$, and passing to the limit gives
\begin{equation}\label{eq:limit}
\sum_{k\in\mathbb{Z}}c_k\,\check g_{\varepsilon_\infty(x)}(x-k)=0,\qquad x\in s+\alpha\mathbb{Z},\qquad \check g(z)=\overline{g(-z)}.
\end{equation}
This step uses only the decay of the windows, not their Gaussian shape.

\medskip

\emph{Step 2 (Gaussian shift-invariant functions).}
For real $z$, $\check g_0(z)=e^{-\beta z^2}$ with $\beta=\pi i\bar\tau$, so $\operatorname{Re}\beta=\pi\operatorname{Im}\tau>0$, and $\check g_i(z)=e^{-\pi i\delta_iz^2}\check g_0(z)$. Since $\delta_i\alpha\in\mathbb{Z}$, the chirp can be absorbed into the coefficients: for $x\in s+\alpha\mathbb{Z}$,
\begin{equation}
\sum_k c_k\,\check g_i(x-k)=e^{-\pi i\delta_ix^2}F_i(x),\qquad F_i(z)=\sum_{k\in\mathbb{Z}}c_k^{(i)}e^{-\beta(z-k)^2},
\end{equation}
with $c_k^{(i)}=c_k\,e^{-\pi i\delta_ik^2+2\pi i\delta_isk}$. Each $F_i$ is an entire function, not identically zero (as $|c_0^{(i)}|=1$), with $|F_i(t+is)|\lesssim e^{\kappa_\beta s^2}$ for $t,s\in\R$, where $\kappa_\beta=|\beta|^2/\operatorname{Re}\beta$, and $F_i(z+i\pi/\beta)=e^{\pi^2/\beta-2\pi iz}F_i(z)$ for all $z\in\mathbb{C}$. By \eqref{eq:limit}, $F_i$ vanishes at every $x\in s+\alpha\mathbb{Z}$ with $\varepsilon_\infty(x)=i$.

\medskip

\emph{Step 3 (Counting zeros).}
The product $F=F_0\cdots F_{M-1}\not\equiv0$ vanishes on all of $s+\alpha\mathbb{Z}$. By the functional equation in Step~2, whose factor $e^{\pi^2/\beta-2\pi iz}$ never vanishes, $F$ also vanishes on $s+\alpha\mathbb{Z}+\frac{i\pi}{\beta}\mathbb{Z}$, a translate of a lattice in $\mathbb{C}$ of covolume $\alpha\pi/\kappa_\beta$, while $|F(t+is)|\lesssim e^{M\kappa_\beta s^2}$. Jensen's formula shows that an entire function $F\not\equiv0$ with $|F(t+is)|\le Ce^{Ks^2}$ that vanishes on a translate of a lattice of covolume $V$ satisfies $\pi\le KV$. Hence $\pi\le M\kappa_\beta\cdot\alpha\pi/\kappa_\beta$, i.e., $D(\Lambda)=1/\alpha\le M$, a contradiction.

\medskip

For the case $M=1$, this recovers the lattice case of the celebrated Lyubarskii--Seip--Wallstén theorem~\cite{Lyu92,Sei92,SeiWal92}. Heuristically, each $F_i$ can vanish on a set of density at most one, and together they must cover a set of density $1/\alpha$.

\subsection*{Use of generative AI}
This work is based on the authors' attempt to find a counterexample to the Gaussian weaving frames conjecture at density 2, using Zak transforms to create a density defect. The density-$3/2$ counterexample (example \ref{ex:density32}) was then detected numerically using Microsoft Copilot based on the reasoning model ChatGPT-5.6 Sol (OpenAI). Parts of Sections 3 and 4 were developed in discussions with Claude Opus 5.5 (Anthropic). All statements and proofs were checked by the authors, who take full responsibility for the results presented.


\begin{thebibliography}{99}
\bibitem{BCGLL16} T.~Bemrose, P.~G.~Casazza, K.~Gr\"ochenig, M.~C.~Lammers, R.~G.~Lynch, Weaving frames, \emph{Oper.\ Matrices} \textbf{10} (2016), no.~4, 1093--1116, \href{https://doi.org/10.7153/oam-10-61}{doi:10.7153/oam-10-61}.

\bibitem{Fau19} M.~Faulhuber, On the parity under metaplectic operators and an extension of a result of Lyubarskii and Nes, \emph{Results Math.} \textbf{75} (2020), Paper No.~8, \href{https://doi.org/10.1007/s00025-019-1134-4}{doi:10.1007/s00025-019-1134-4}.

\bibitem{FP26} M.~Faulhuber, P.~Petersen, The frame set of the first Hermite function, preprint (2026), \href{https://arxiv.org/abs/2609.02610}{arXiv:2609.02610}, \href{https://doi.org/10.48550/arXiv.2609.02610}{doi:10.48550/arXiv.2609.02610}.

\bibitem{Lem26} J.~Lemvig, On the Gabor frame set of polynomial--Gaussian windows, preprint (2026), \href{https://arxiv.org/abs/2611.05337}{arXiv:2611.05337}, \href{https://doi.org/10.48550/arXiv.2611.05337}{doi:10.48550/arXiv.2611.05337}.

\bibitem{Lyu92} Yu.~I.~Lyubarskii, Frames in the Bargmann space of entire functions, in: \emph{Entire and Subharmonic Functions}, Adv.\ Soviet Math.~11, Amer.\ Math.\ Soc., Providence, RI (1992), 167--180, \href{https://doi.org/10.1090/advsov/011}{doi:10.1090/advsov/011}.

\bibitem{LN13} Yu.~I.~Lyubarskii, P.~G.~Nes, Gabor frames with rational density, \emph{Appl.\ Comput.\ Harmon.\ Anal.} \textbf{34} (2013), no.~3, 488--494, \href{https://doi.org/10.1016/j.acha.2012.09.001}{doi:10.1016/j.acha.2012.09.001}.

\bibitem{Sei92} K.~Seip, Density theorems for sampling and interpolation in the Bargmann--Fock space I, \emph{J.\ Reine Angew.\ Math.} \textbf{429} (1992), 91--106, \href{https://doi.org/10.1515/crll.1992.429.91}{doi:10.1515/crll.1992.429.91}.

\bibitem{SeiWal92} K.~Seip, R.~Wallst\'en, Density theorems for sampling and interpolation in the Bargmann--Fock space II, \emph{J.\ Reine Angew.\ Math.} \textbf{429} (1992), 107--114, \href{https://doi.org/10.1515/crll.1992.429.107}{doi:10.1515/crll.1992.429.107}.

\bibitem{ZibZee97} M.~Zibulski, Y.~Y.~Zeevi, Analysis of multiwindow Gabor-type schemes by frame methods, \emph{Appl.\ Comput.\ Harmon.\ Anal.} \textbf{4} (1997), 188--221, \href{https://doi.org/10.1006/acha.1997.0209}{doi:10.1006/acha.1997.0209}.

\bibitem{OAI26a} OpenAI, On the Navier--Stokes Millennium Prize Problem,
  research publication, September 8, 2026, with a Lean formalization.
  \url{https://openai.com/index/navier-stokes-solution/}

\bibitem{OAI26b} OpenAI, Sharing AI progress in mathematics, research publication, October 6, 2026; manuscripts and Lean formalizations in the GitHub repository \texttt{openai/math}.\\
\url{https://openai.com/index/sharing-ai-progress-in-mathematics/}

\bibitem{Alp26} L.~Alp\"oge, Remark,
  announcement note dated November 20, 2026, with a formal proof in Lean~4.\\
  \url{https://alpo.ge/remark.pdf}

\bibitem{LeanRH26} Lean FRO and Mathlib Initiative, \emph{Lean verification of the Riemann Hypothesis}, joint statement, Lean community blog, November 21, 2026.
\url{https://leanprover-community.github.io/blog/posts/riemann-hypothesis/}
\end{thebibliography}
\end{document}